\documentclass[a4paper,11pt,twoside=semi]{article}

\usepackage{pdfpages}
\usepackage[utf8]{inputenc} 
\usepackage{csquotes}
\MakeOuterQuote{"}
\usepackage{dsfont}
\usepackage{amsmath,amssymb,amsfonts,enumerate,graphicx,mathtools}
\usepackage{upgreek} 
\usepackage{hyperref} 
\hypersetup{hidelinks} 
\usepackage{faktor} 

\usepackage{tikz} 
\usepackage{tikz-cd}
\usetikzlibrary{babel}
\usetikzlibrary{calc}
\tikzcdset{every label/.append style = {font = \small}}

\usepackage{microtype} 

\allowdisplaybreaks

\usepackage{amsthm}
\usepackage{thmtools}

\usepackage[nameinlink]{cleveref} 

\newtheoremstyle{customtheorem}
  {12pt} 
  {12pt} 
  {\itshape} 
  {} 
  {\bfseries} 
  {.} 
  {.5em} 
  {} 

\newtheoremstyle{customdefinition}
  {12pt} 
  {12pt} 
  {} 
  {} 
  {\bfseries} 
  {.} 
  {.5em} 
  {} 

\newtheorem{theorem}{Theorem}
\newtheorem{lemma}[theorem]{Lemma}
\newtheorem{proposition}[theorem]{Proposition}
\newtheorem{corollary}[theorem]{Corollary}

\newcommand{\C}{\mathbb{C}}

\newcommand{\R}{\mathbb{R}}

\newcommand{\D}{\mathcal{D}}
\let\slashedo\O
\renewcommand{\O}{\mathcal{O}}

\newcommand{\del}{\partial}
\newcommand{\dol}{\overline{\partial}}
\newcommand{\dd}[2]{\frac{\partial #1}{\partial #2}}
\newcommand{\cz}{\conj{z}}

\newcommand{\conj}[1]{
  \overline{#1}
}

\DeclareMathOperator{\re}{\mathrm{Re}}
\DeclareMathOperator{\im}{\mathrm{Im}}

\newcommand\restr[2]{{
  \left.\kern-\nulldelimiterspace 
  #1 
  \vphantom{\big|} 
  \right|_{#2} 
  }}

\newcommand\inner[2]{
  \langle #1, #2 \rangle
  }

\DeclarePairedDelimiter{\norm}{\lVert}{\rVert}
\DeclarePairedDelimiter{\abs}{\vert}{\vert}
\DeclarePairedDelimiter{\Abs}{\Big\vert}{\Big\vert}
\DeclarePairedDelimiter{\Norm}{\Big\lVert}{\Big\rVert}

\DeclarePairedDelimiterX{\set}[2]{\{}{\}}{#1\;\delimsize\vert\;\mathopen{} #2}
\DeclarePairedDelimiterX{\scp}[2]{\langle}{\rangle}{#1,#2} 

\DeclareMathOperator{\supp}{supp}

\DeclareMathOperator{\loc}{loc}

\DeclareMathOperator{\sing}{sing}
\DeclareMathOperator{\reg}{reg}

\title{$L^2$-regular solution of the $\dol$-equation in middle-dimensional degree near $A_1$-singularities}
\author{Eike Jesinghaus \\ \small Universität zu Köln}
\date{\today}

\begin{document}

\maketitle

\begin{abstract}
We consider the equation $\dol u = f$ for $f$ a square-integrable $\dol$-closed complex differential form of type $(p,q)$, $q > 0$, around the origin of the singular variety $X = \{x_1 x_2 = x_3^2\} \subset \C^3$. For $p+q \geq 2$, in particular for $p+q = 2 = \dim_\C X$, we show the existence of a solution $u$ satisfying an $L^2$-estimate. This solution can be approximated by compactly supported smooth forms.
\end{abstract}

\section{Introduction}

Let $X \subset \C^N$ be an $n$-dimensional complex-analytic variety with isolated singularity at the origin. $X$ inherits a Kähler metric by the ambient $\C^N$. We interpret $\dol$ on $X$ in the distributional sense. Let $f$ a $\dol$-closed complex square-integrable $(p,q)$ differential form, $q > 0$, around the origin, that is, on the regular part of $X$ contained in a ball around $0$. In a paper by Fornæss, $\slashedo$vrelid and Vassiliadou it was shown that in this general setting, one can obtain solutions of $\dol u = f$ for the case $p+q > n$. For the case $p+q < n$ one can at least show the existence of a closed subspace $H$ of finite codimension in $\ker \dol$ such that there is a solution when $f \in H$. In both cases the authors present $L^2$-estimates for $u$. In the latter case, the authors show that for $p + q \leq n - 2$ the solution can be approximated by smooth compactly supported forms $u_k$ such that $u_k \rightarrow u$ and $\dol u_k \rightarrow \dol u = f$ in $L^2_{(\bullet,\bullet)}$. The case $p+q = n$, however, is elusive to their methods.

Let $\Sigma \subset \C^3$ be a complex subvariety with an isolated singularity in the origin. In their paper \cite{FG}, Fornæss and Estela A. Gavosto solved the $\dol$-equation for continuous $(0,1)$ forms on $\Sigma$ near the singularity with Hölder-estimates. The idea was to transfer the problem along a covering $\Sigma \rightarrow \C^2$, solve the $\dol$-equation in $\C^2$, and then pull-back the solution to $\Sigma$. In the special case of the varieties
\begin{align*}
	X_N &= \set{(x_1, x_2, x_3) \in \C^3}{x_1 x_2 = x_3^N}, \\*
	Y_N &= \set{(y_1, y_2, y_3) \in \C^3}{y_1^2 y_3 + y_2^2 = y_3^{N+1}},
\end{align*}
for $N \geq 2$, the authors did all necessary calculations. Building on that paper, Acosta and Zeron presented a simplified version of that idea in \cite{AZ} which uses a covering map $\C^2 \rightarrow \Sigma$.

In this paper, we will consider the first mentioned $L^2$ version of the problem. Mirroring the techniques of Acosta-Zeron, we give an example of a singular variety $X\subset \C^3$ which admits solutions even in the case $p+q = n = 2$, satisfying an $L^2$ estimate and admitting approximation by compactly supported smooth forms. We consider the following variety, which has a singularity of type $A_1$ in the origin:
\[
X = X_2 = \set{(x_1, x_2, x_3) \in \C^3}{x_1 x_2 = x_3^2}.
\]
The regular part $\reg X$ inherits a metric from the ambient $\C^3$ which is given by its fundamental form
\[
\omega_X = \frac{i}{2} \del \dol \Big(\restr{\norm{\cdot}_{\C^3}}{X}\Big).
\]
By $\Omega_X$ we denote the corresponding volume form on $\reg X$.

Our main result is given by the following theorems.

\begin{theorem}\label{theorem-1}
	Let $B = B(0,r) \subset \C^2$ be an open ball of radius $r > 0$ around the origin. Let $Y = F(B) \cap \reg X$ and let $f \in L^2_{(p,q)}(Y)$, where $q > 0$ and $p + q \geq 2$, such that $\dol f = 0$ in the sense of distributions. Then there exists a $(p, q-1)$ form $u \in L^2_{(p,q-1)}(Y)$ with
	\[
	\dol u = f
	\]
	in the sense of distributions, satisfying the $L^2$-estimate
	\[
	\int_Y \frac{\norm{u}_X^2 \Omega_X}{\norm{x}(1+\norm{x})^2} \leq 2 \sqrt{2} \cdot 9^{p+q} \cdot \int_Y \norm{f}_X^2 \Omega_X.
	\]
	The solution can be approximated by compactly supported smooth forms $u_k \in C^\infty_{(p,q-1)}(Y)$ such that $u_k \rightarrow u$ and $\dol u_k \rightarrow \dol u = f$ in $L^2_{(\bullet,\bullet)}(Y)$.
\end{theorem}

\begin{theorem}\label{theorem-2}
	With the notations from \Cref{theorem-1}, there is a sequence $(u_j) \subset \D_{p,q-1}(Y)$ of compactly supported smooth forms with $\supp u_j \cap \sing X = \emptyset$, such that $u_j \rightarrow u$ and $\dol u_j \rightarrow \dol u$ with respect to $\norm{\cdot}_{L^2(Y)}$.
\end{theorem}

The proof uses the canonical holomorphic covering map $F: \C^2 \rightarrow X$ given by
\[
F: (z_1, z_2) \mapsto (z_1^2, z_2^2, z_1 z_2).
\]
Pulling back the metric given by $\omega$ along $F$ gives a degenerate metric $g$ on $\C^2$. We proof the following estimate:

\begin{lemma}\label{lemma-1}
At $z \in \C^2$, for every tangent vector $v \in T_z \C^2$ we have
\[
\frac{1}{2} \norm{z}^2 \inner{v}{v}_z \leq g_z(v, v) \leq \frac{9}{2} \norm{z}^2 \inner{v}{v}_z,
\]
where $\inner{\cdot}{\cdot}_z$ is the standard hermitian metric at $z$.
\end{lemma}

From this will follow

\begin{corollary}\label{cor-1}
For a differential form $f$ of degree $k$ we have
\[
\Big( \frac{2}{9} \Big)^k \norm{z}^{-2k} \inner{f_z}{f_z}_z \leq g_z(f_z, f_z) \leq 2^k \norm{z}^{-2k} \inner{f_z}{f_z}_z
\]
at every $z$ for the induced inner products on differential forms.
\end{corollary}

We estimate the volume form $\Omega_g$ with respect to the standard euclidian volume form $\Omega$ by

\begin{lemma}\label{lemma-2}
At every $z \in \C^2$, we have
\[
4 \norm{z}^4 \Omega \leq \Omega_g \leq 8 \norm{z}^4 \Omega.
\]
\end{lemma}

Putting everything together, we obtain the following

\begin{proposition}\label{prop-1}
A $k$-form $f$ in $\C^2$ is $L^2$ with respect to g if and only if $\norm{z}^{2-k} f$ is $L^2$ with respect to the standard metric, due to the estimate
\[
4 \cdot \Big( \frac{2}{9} \Big)^k (\norm{z}^{2-k} f, \norm{z}^{2-k} f) \leq (f,f)_g \leq 8 \cdot 2^k (\norm{z}^{2-k} f, \norm{z}^{2-k} f)
\]
with $(\cdot, \cdot)$ and $(\cdot, \cdot)_g$ denoting the global inner products on differential forms induced by the standard metric and $g$ respectively.
\end{proposition}

This will enable us to proof our main result by mirroring the aforementioned techniques of Acosta-Zeron.

\section{Calculations for the degenerate metric}

Since the fundamental form of the induced Riemannian metric $g_X$ on $X$ is given by
\[
\omega_X = \frac{i}{2}\del\dol\Big(\restr{\norm{\cdot}_{\C^3}^2}{X}\Big),
\]
the pulled back Riemannian metric $g$ is given by the fundamental form
\[
\omega = F^* \omega_X = \frac{i}{2}\del\dol\Big(F^* (\restr{\norm{\cdot}_{\C^3}^2}{X}\Big)
\]
and the identity $g(\cdot,\cdot) = -\omega(J(\cdot),\cdot)$, with $J$ denoting the almost-complex structure on the complex manifold $\C^2$.
Since
\begin{align*}
\del\dol F^*\norm{\cdot}^2_{\C^3} = &(4\abs{z_1}^2 + \abs{z_2}^2) dz_1 \wedge d\cz_1 + \conj{z_1} z_2 dz_1 \wedge d\cz_2 \\ &+ z_1 \conj{z_2} dz_2 \wedge d\cz_1 + (4\abs{z_2}^2 + \abs{z_1}^2) dz_2 \wedge d\cz_2.
\end{align*}
the metric is given as
\[
\begin{split}
	g_z(V,W) = -\frac{i}{2}
	\Big(
	(4\abs{z_1}^2 + \abs{z_2}^2) dz_1 \wedge d\cz_1 + \conj{z_1} z_2 dz_1 \wedge d\cz_2 + \\
	+ z_1 \conj{z_2} dz_2 \wedge d\cz_1 + (4\abs{z_2}^2 + \abs{z_1}^2) dz_2 \wedge d\cz_2
	\Big)(JV, W).
\end{split}
\]
Fix a $z \in \C^2$. Let $v, w$ be two tangent vectors at $z$,
\[
v = \sum_{j=1}^2 \alpha_j \dd{}{x_j} + \beta_j \dd{}{y_j}, \qquad w = \sum_{j=1}^2 \gamma_j \dd{}{x_j} + \delta_j \dd{}{y_j}.
\]
Since $dz_j \wedge d\cz_j = -2i dx_j \wedge dy_j$, $j = 1, 2$, we have
\[
(dz \wedge d\cz_j)(Jv,w) = -2i(\alpha_j \gamma_j + \beta_j \delta_j).
\]
With $dz_1 \wedge d\cz_2 = dx_1 \wedge dx_2 - i(dx_2 \wedge dy_1 + dx_1 \wedge dy_2) + dy_1 \wedge dy_2$ we get
\begin{align*}
dz_1 \wedge d\cz_2(Jv,w) = &-\beta_1 \gamma_2 + \beta_2 \gamma_1 - i(-\beta_2 \delta_1 - \alpha_1 \gamma_2 - \beta_1\delta_2 - \alpha_2 \gamma_1) \\&+ \alpha_1 \delta_2 - \alpha_2 \delta_1.
\end{align*}
and analogously
\begin{align*}
dz_1 \wedge d\cz_2(Jv,w) = &-(-\beta_1 \gamma_2 + \beta_2 \gamma_1) - i(-\beta_2 \delta_1 - \alpha_1 \gamma_2 - \beta_1\delta_2 - \alpha_2 \gamma_1) \\&- \alpha_1 \delta_2 - \alpha_2 \delta_1.
\end{align*}
This shows $dz_2 \wedge d\cz_1 (Jv,w) = -\conj{dz_1 \wedge d\cz_2 (Jv,w)}$. Writing $Z = dz_1 \wedge d\cz_2 (Jv,w)$ we see
\begin{align*}
	g_z(v,w)
	&= -\frac{i}{2} \Big(
	(4\abs{z_1}^2 + \abs{z_2}^2)2i(\alpha_1 \gamma_1 + \beta_1 \delta_1) + \conj{z_1} z_2 Z - z_1 \conj{z_2} \conj{Z} + \\
	&\qquad\qquad +(4\abs{z_2}^2 + \abs{z_1}^2)2i(\alpha_2 \gamma_2 + \beta_2 \delta_2)
	\Big).
\end{align*}
Since
\[
\conj{z_1} z_2 Z - z_1 \conj{z_2} \conj{Z} = 2i\im(\conj{z_1} z_2 Z) = 2i(\re(\conj{z_1} z_2)\im(Z) + \im(\conj{z_1} z_2)\re(Z))
\]
we finally get
\begin{align*}
	g_z(v,w)
	&= (4\abs{z_1}^2 + \abs{z_2}^2)(\alpha_1 \gamma_1 + \beta_1 \delta_1) \\*
	& + \re(\conj{z_1}z_2)(\beta_2 \delta_1 + \alpha_1 \gamma_2 + \beta_1 \delta_2 + \alpha_2 \gamma_1) \\*
	& + \im(\conj{z_1}z_2)(-\beta_1 \gamma_2 + \beta_2 \gamma_1 + \alpha_1 \delta_2 - \alpha_2 \delta_1) \\*
	& + (4\abs{z_2}^2 + \abs{z_1}^2)(\alpha_2 \gamma_2 + \beta_2 \delta_2).
\end{align*}

Now, one easily checks that $g_z(Jv,Jv) = g_z(v,v)$. This makes $h = g - i\omega$ a hermitian metric which we can compare with the standard metric (see for example \cite[Proposition 8.4]{Lee}). Since for our purposes we only care about norms of differential forms, it suffices to continue with only the underlying Riemannian metric $g$.

\begin{proof}[Proof of \Cref{lemma-1}]
We have
\[
g_z(v,v) = (4\abs{z_1}^2 + \abs{z_2}^2)(\alpha_1^2 + \beta_1^2) + (4\abs{z_2}^2 + \abs{z_1}^2)(\alpha_2^2 + \beta_2^2) + S
\]
with
\[
S = 2[\re(\cz_1 z_2)(\alpha_1 \alpha_2 + \beta_1 \beta_2) + \im(\cz_1 z_2)(\alpha_1 \beta_2 - \beta_1 \alpha_2)].
\]
Brute-force esimation gives
\begin{equation}\label{eq-1}
\norm{z}^2 \inner{v}{v} - \abs{S} \leq g_z(v,v) \leq 4\norm{z}^2 \inner{v}{v} + \abs{S}.
\end{equation}
Writing $\zeta_j = \alpha_j + i\beta_j$ for $j=1,2$ we see
\begin{align*}
	S &= 2[\re(\cz_1 z_2) \re(\zeta_1 \conj{\zeta_2}) + \im(\cz_1 z_2) \im(\zeta_1 \conj{\zeta_2})] \\
	&= 2 \re(\cz_1 z_2 \conj{\zeta_1} \zeta_2)
\end{align*}
and thus
\begin{align*}
\abs{S} &\leq 2\abs{\cz_1 z_2} \cdot \abs{\zeta_1 \zeta_2} \\
&\leq (\abs{z_1}^2 + \abs{z_2}^2) \cdot \frac{1}{2}(\abs{\zeta_1}^2 + \abs{\zeta_2}^2) \\
&= \frac{1}{2}\norm{z}^2 \inner{v}{v}.
\end{align*}
Combining with \cref{eq-1} the proof is done.
\end{proof}

We will need the following consequence of Hadamard's inequality (see for example \cite[Theorem 14.1.1]{Garling}).

\begin{lemma}\label{lemma-hadamard}
	Let $M \in \R^{n \times n}$ be a symmetrical, positive definite matrix. Then
	\[
	\det M \leq \prod_{j=1}^n m_{jj},
	\]
	where the $m_{jj}$ are the diagonal components of $M$.
\end{lemma}
\begin{proof}
	By hypothesis there is a Cholesky decomposition $M = A^T A$ with $A$ an upper triangular matrix. Then $\det M = \det(A^T)\det(A) = \det(A)^2$. By Hadamard's inequality,
	\[
	\abs{\det A} \leq \prod_{j=1}^n \Big( \sum_{k=1}^n \abs{a_{kj}}^2 \Big)^\frac{1}{2} = \prod_{j=1}^n \norm{a_j},
	\]
	where $a_j = (a_{kj})$ is the $j$-th column vector of $A$. But $m_{jj} = a_j \cdot a_j = \norm{a_j}^2$. Thus we have
	\[
	\det(M) = \abs{\det(A)}^2 \leq \prod_{j=1}^n \norm{a_j}^2 = \prod_{j=1}^n m_{jj}. \qedhere
	\]
\end{proof}

This enables us to proof \Cref{cor-1} as a direct consequence of \Cref{lemma-1} and the following 

\begin{proposition}
	Let $a,b$ be two inner products on a finite dimensional real vector space $V$. Suppose there exist numbers $\alpha, \beta > 0$ such that
	\[
	\alpha \norm{v}_b \leq \norm{v}_a \leq \beta \norm{v}_b.
	\]
	Then for any differential form $\omega$ of degree $k$:
	\[
	\frac{1}{\beta^k} \norm{\omega}_b \leq \norm{\omega}_a \leq \frac{1}{\alpha^k} \norm{\omega}_b.
	\]
\end{proposition}
\begin{proof}
	For a 1-form $f$ we have
	\[
	\norm{f}_b = \sup_{v \in V \setminus \{0\}} \frac{f(v)}{\norm{v}_a} \leq \sup_{v \in V \setminus \{0\}} \frac{f(v)}{\alpha \norm{v}_b} = \frac{1}{\alpha} \norm{f}_b
	\]
	and analogously
	\[
	\norm{f}_a \geq \frac{1}{\beta} \norm{f}_b,
	\]
	so for 1-forms we are done. Now, let
	\[
	\set{f_{j_1} \wedge \dots \wedge f_{j_k}}{j_1 < \dots < j_k}
	\]
	be a basis for $k$-forms which is orthogonal with respect to $b$. Since the matrix $A = [(a(f_r, f_s))_{rs}]$ is symmetric and positive definite, we have $\det A \leq \prod A_{rr}$ by \Cref{lemma-hadamard}. Thus, for all $J = \{j_1 < \dots < j_k\}$ we find
	\begin{align*}
		\norm{f^J}_a^2 &= \det[(a(f_{j_r}, f_{j_s}))_{rs}] \leq \prod_{r=1}^k a(f_{j_r}, f_{j_r}) \\
		&\leq \prod_{r=1}^k \frac{1}{\alpha^2} b(f_{j_r}, f_{j_r}) = \frac{1}{\alpha^{2k}} \prod_{r=1}^k b(f_{j_r}, f_{j_r}) \\
		&= \frac{1}{\alpha^{2k}} \det[b(f_{j_r}, f_{j_s}))_{rs}] = \frac{1}{\alpha^{2k}} \norm{f^J}_b^2.
	\end{align*}
	Analogously,
	\[
	\frac{1}{\beta^{2k}}\norm{\omega^J}_b^2 \leq \norm{\omega^J}_a^2.\qedhere
	\]
\end{proof}

Thus follows \Cref{cor-1}.

We estimate the volume form $\Omega_g$, again, by brute force.

\begin{proof}[Proof of \Cref{lemma-2}]
We have $$\Omega_g = \sqrt{\det g_z}\; dx_1 \wedge dy_1 \wedge dx_2 \wedge dy_2.$$

Writing
\[
A = 4\abs{z_1}^2 + \abs{z_2}^2, \quad B = 4\abs{z_2}^2 + \abs{z_1}^2,\\ \quad C = \re(\conj{z_1}z_2), \quad D = \im(\conj{z_1}z_2)
\]
we see
\[
\det g_z = \det
\begin{bmatrix}
	A & 0 & C & D \\
	0 & A & -D & C \\
	C & -D & B & 0 \\
	D & C & 0 & B
\end{bmatrix}
= (A B - C^2 - D^2)^2.
\]
Consequentially,
\[
\sqrt{\det g_z} = A B - C^2 - D^2 = 4\norm{z}^4 + 8\abs{z_1}^2\abs{z_2}^2.
\]
We immediately see
\[
4 \norm{z}^4 \leq \sqrt{\det g_z} \leq 8 \norm{z}^4,
\]
finishing the proof.
\end{proof}

This gives per definition the inequality
\[
4 \cdot \Big( \frac{2}{9} \Big)^k (\norm{z}^{2-k} f, \norm{z}^{2-k} f) \leq (f,f)_g \leq 8 \cdot 2^k (\norm{z}^{2-k} f, \norm{z}^{2-k} f),
\]
proving \Cref{prop-1}.

This inequality empowers us to show our result.

\section{Proof of \Cref{theorem-1}}

We will use Hörmander's classical theorem (\cite[Theorem 4.4.2]{H2}) to achieve our proof. We denote by $L^2_{p,q}(U,\loc)$ the space of locally square-integrable forms of type $(p,q)$ and by $L^2_{p,q}(U,\varphi)$ the weighted $L^2$ space of $(p,q)$ forms $\beta$ satisfying
\[
\int_U \abs{\beta} e^{-\varphi} d\lambda < \infty,
\]
where $d\lambda$ denotes the Lebesgue measure. Then, by Hörmander,

\begin{theorem}\label{theorem-hormander-losung}
	Let $U \subset \C^n$ be a pseudoconvex open set and $\varphi$ plurisubharmonic on $U$. For every $\beta \in L^2_{p,q+1}(U, \varphi)$ with $\dol \beta = 0$ there is $\gamma \in L^2_{p,q}(U, \loc)$ with $\dol \gamma = \beta$ satisfying
	\[
	\int_U \abs{\gamma}^2 e^{-\varphi}(1 + \norm{z}^2)^{-2} d\lambda \leq \int_U \abs{\beta}^2 e^{-\varphi} d\lambda.
	\]
\end{theorem}

We will now proof our main result by applying techniques closely resembling those of Acosta-Zeron.

\begin{proof}[Proof of \Cref{theorem-1}]
	We write $B_g$ for the ball $B$ as lying in $\C^2_g$, that is in $\C^2$ equipped with our degenerate metric $g$. We have $\eta = F^* f \in L^2_{p,q}(B_g)$ with $\norm{\eta}_{g} = 2\norm{f}_{X}$. Equivalently, $\norm{z}^{2-(p+q)} \eta \in L^2_{p,q}(B\setminus\{0\})$. Thus,
	\[
	\eta \in L^2_{p,q}(B \setminus \{0\}, \varphi)
	\]
	with
	\[
	\varphi(z) = -\log{\norm{z}^{4-2(p+q)}}.
	\]
	Since $p+q \geq 2$, this is plurisubharmonic.
	
	To use \Cref{theorem-hormander-losung} we need a $\dol$-closed form on the whole of $B$, as $B \setminus \{0\}$ isn't pseudoconvex. But, if $\dol \eta = 0$ on $B \setminus \{ 0 \}$, this follows by a general extension property of $\dol$-closed $L^2$ forms (see \cite{Rup09}[Theorem 3.2]). Thus it suffices to show closedness on $B \setminus \{0\}$.
	
	To this end we show commutativity of $F^*$ and $\dol$. Since we are working in the sense of distributions, we want to show
	\[
	\int_B F^* f \wedge \dol \alpha = 0 \qquad \forall \alpha \in \D_{2-p, 1-q}(B\setminus\{0\}),
	\]
	with the convention of $\D_{p,-1} = \{0\}$.
	The automorphism $\phi: z \mapsto -z$ is orientation preserving. A simple change of coordinates gives
	\[
	\int_B F^* f \wedge \dol \alpha = \int_B F^* f \wedge \dol \phi^* \alpha.
	\]
	The form $\alpha + \phi^* \alpha$ is invariant under $\phi^*$. Hence there is a $\beta \in \D_{2-p, 1-q}(F(B) \setminus \{0\})$ with $F^* \beta = \alpha + \phi^* \alpha$. This gives
	\[
	\int_B F^* f \wedge \dol \alpha = \frac{1}{2} \int_B F^* f \wedge \dol(\alpha + \phi^* \alpha) = \frac{1}{2} \int_{F(B)} f \wedge \dol \beta = 0
	\]
	which we wanted to show.
	
	Now, applying \Cref{theorem-hormander-losung}, we get a solution $\omega \in L^2_{p,q-1}(B,\loc)$ with $\dol \omega = \eta$ and
	\[
	\int_B \norm{\omega}^2 e^{-\varphi} (1 + \norm{z}^2)^{-2} d\lambda \leq \int_B \norm{\eta}^2 e^{-\varphi} d\lambda.
	\]
	In particular $\omega \in L^2_{p,q-1}(B,\varphi)$. Thus
	\[
	\norm{z}^{2-(p+q)} \omega = \norm{z}^{2-(p+q-1)} \frac{\omega}{\norm{z}} \in L^2_{p,q-1}(B).
	\]
	This is equivalent to $\omega /\norm{z} \in L^2_{p,q-1}(B_g)$ by \Cref{prop-1}. The form
	\[
	\gamma := \omega + \phi^* \omega \in L^2_{p,q-1}(B,\varphi)
	\]
	is $\phi^*$-invariant. Thus there exists $\sigma \in L^2_{p,q-1}(F(B))$ with $F^* \sigma = \gamma$.

	We have
	\[
	F^* \dol \sigma = \dol F^* \sigma = \dol \omega + \phi^* \dol \omega = 2 F^* f.
	\]
	The pullback $F^*$ is injective. Hence $\dol \sigma = 2 f$ and $u = \sigma / 2$ is a solution to
	\[
	\dol u = f.
	\]
	
	To get the estimate, notice
	\[
		2\norm{F(z)}^2 = 2\abs{z_1^2}^2 + 2\abs{z_2^2}^2 + 2\abs{z_1 z_2}^2 \geq \norm{z}^4.
	\]
	This gives
	\[
	\int_Y \frac{\norm{u}^2_X \Omega_X}{\norm{x}(1 + \norm{x})^2} = \frac{1}{2} \int_B \frac{\norm{\omega}^2_g \Omega_g}{\norm{F(z)}(1 + \norm{F(z)})^2} \leq \sqrt{2}\int_B \frac{\norm{\omega}_g^2 \Omega_g}{\norm{z}^2(1 + \norm{z}^2)^2}.
	\]
	Now, by \Cref{prop-1} we have
	\begin{align*}
		\int_B \frac{\norm{\omega}_g^2 \Omega_g}{\norm{z}^2(1 + \norm{z}^2)^2}
		&\leq 8 \cdot 2^{p+q-1} \int_B \frac{\Norm{\norm{z}^{2-(p+q-1)} \omega}^2 \Omega_{\C^2}}{\norm{z}^2(1+\norm{z}^2)^2} \\*
		&\leq 2^{p+q+2} \int_B \norm{\eta}^2 e^{-\varphi} d\lambda.
	\end{align*}
	Another application of \Cref{prop-1} gives
	\[
	\int_B \norm{\eta}^2 e^{-\varphi} d\lambda \leq \frac{1}{4} \cdot \Big(\frac{9}{2} \Big)^{p+q} \int_B \norm{\eta}^2_g \Omega_g = \frac{1}{4} \cdot \Big(\frac{9}{2} \Big)^{p+q} \cdot 2 \int_Y \norm{f}^2_X \Omega_X.
	\]
	In total,
	\[
		\int_Y \frac{\norm{u}^2_X \Omega_X}{\norm{x}(1 + \norm{x})^2}
		\leq 2\sqrt{2}\cdot 9^{p+q} \int_Y \norm{f}^2_X \Omega_X. \qedhere
	\]
\end{proof}

\begin{proof}[Proof of \Cref{theorem-2}]
We use the same notations and procedures as in the proof of \Cref{theorem-1}. For $\eta = F^* f$ we gain a solution $\omega \in L^2_{p,q-1}(B, \varphi)$ which we will approximate by forms $\omega_k$.

To construct such a sequence, we use a method seen in \cite{FOV}. Let $\rho_k: \R \rightarrow [0,1]$ be smooth forms with $\rho_k(x) = 1$ for $x \leq k$ and $\rho_k(x) = 0$ for $x \geq k+1$. Assume furthermore that $\abs{\rho_k} \leq 2$ for all $k,x$. Let
\[
r: \C^2 \rightarrow \Big[0, \frac{1}{2}\Big]: z \mapsto \begin{cases}
	\norm{z}^2, & \textrm{ if } \norm{z}^2 \leq \frac{1}{4} \\
	\frac{1}{2}, & \textrm{ if } \norm{z}^2 \geq \frac{1}{2} \\
\end{cases}.
\]
This function is monotonically increasing in $\norm{z}^2$. Define
\[
\mu_k(z) := \rho_k(\log(-\log r(z))).
\]
Then $\mu_k(z) = 1$ for $r(z) \geq e^{-e^k}$ and $\mu_k(0) = 0$ for $r(z) \leq e^{-e^{k+1}}$. We assert that $\omega_k = \mu_k \omega$ is the sequence we are looking for.

Obviously,
\[
\inner{\mu_k \omega - \omega}{\mu_k \omega - \omega}_z = \abs{\mu_k(z) - 1}^2 \inner{\omega}{\omega}_z.
\]
Since pointwise $\mu_k(x) \rightarrow 1$ we see pointwise $\inner{\mu_k \omega - \omega}{\mu_k \omega - \omega}_z \rightarrow 0$. Also, $\inner{\mu_k \omega - \omega}{\mu_k \omega - \omega}_z \leq \inner{\omega}{\omega}_z$. Thus,
\[
\int_B \inner{\mu_k \omega - \omega}{\mu_k \omega - \omega}_z e^{-\varphi} d\lambda \rightarrow 0
\]
so $\omega_k \rightarrow \omega$ in $L^2_{p,q-1}(B, \varphi)$. This immediately gives $\omega_k \rightarrow \omega$ in $L^2_{p,q-1}(B_g)$.

Now, since $\dol \omega_k = \mu_k \eta + \dol \mu_k \wedge \omega$, we need only show $\dol \mu_k \wedge \omega \rightarrow 0$ to have $\dol \omega_k \rightarrow \dol \omega$. We calculate
\[
\dol \mu_k (z) = \frac{\rho'_k(\log(-\log r(z)))}{r(z) \log r(z)} \sum_{j=1}^n z_j d\cz_j.
\]
For $r(z) > e^{-e^k}$ and $r(z) < e^{-e^{k+1}}$, $\mu_k$ is constant, so $\dol \mu_k (z) = 0$. For $r(z) \in I_k := [e^{-e^{k+1}}, e^{-e^{k}}]$ we have $r(z) = \norm{z}^2$, so
\begin{align*}
\norm{\dol \mu_k}^2_g
&= \sum_{j=1}^n \Abs{\frac{\rho'_k(\log(-\log \norm{z}^2))}{\norm{z}^2 \log \norm{z}^2} z_j}^2 \\
&\leq 4 \sum_{j=1}^n \Abs{\frac{z_j}{\norm{z}^2 \log \norm{z}^2}}^2 = \frac{4}{\norm{z}^2(\log \norm{z}^2)^2}.
\end{align*}
Thus we get
\[
\int_B \norm{\dol \mu_k \wedge u}^2_g dV_g \leq \int_B \frac{4 \chi_k(\norm{z}^2)}{\norm{z}^2(\log \norm{z}^2)^2} \norm{u}^2_g dV_g \rightarrow 0
\]
with $\chi_k$ denoting the characteristic function on $I_k$.

As in the proof of \Cref{theorem-1}, we find forms $\sigma_k$ with $F^* \sigma_k = \omega_k + \phi^* \omega_k$ and $\sigma$ with $F^* \sigma = \omega + \phi^* \omega$. Then,
\[
\int_Y \norm{\sigma_k - \sigma}^2_X dV_X \leq \int_B \norm{\omega_k - \omega}^2_g dV_g \rightarrow 0
\]
and as such $\sigma_k \rightarrow \sigma$ in $L^2_{p,q-1}(Y)$. Taking $u_k := \sigma_k / 2$, we are done.
\end{proof}

\bibliographystyle{alpha}
\bibliography{References}

\end{document}